\documentclass[11pt]{amsart}
\usepackage[T1]{fontenc}
\usepackage[margin=1in]{geometry}
\usepackage{amsmath,amssymb,amsthm,mathtools}
\usepackage{mathrsfs}
\usepackage{tikz}
\usepackage[hidelinks]{hyperref}
\newtheorem{theorem}{Theorem}[section]
\newtheorem{proposition}[theorem]{Proposition}
\newtheorem{lemma}[theorem]{Lemma}
\newtheorem{corollary}[theorem]{Corollary}
\newcommand{\E}{\mathbb E}
\newcommand{\PP}{\mathbb P}
\newcommand{\Z}{\mathbb Z}
\newcommand{\F}{\mathcal F}
\numberwithin{equation}{section}
\title[Unified upper bounds for range-$R$ percolation]{Unified correct-order upper bounds for range-$R$ bond percolation}
\author{Junxi Qiu}
\address{Department of Mathematics, Southern University of Science and Technology, Shenzhen, China}
\email{qiujx2026@mail.sustech.edu.cn}
\date{}
\hypersetup{pdftitle={Unified correct-order upper bounds for range-R bond percolation},pdfauthor={Junxi Qiu}}
\begin{document}
\begin{abstract}
Let $p_c(R)$ be the critical probability for range-$R$ bond percolation
on $\Z^d$, and let $V(R)=(2R+1)^d-1$ be the degree. We prove
upper bounds on $V(R)p_c(R)-1$ of order $R^{-4}\log R$ in dimension
four and $R^{-d}$ in dimensions five and six. These bounds agree
in order with the lower bounds of Hong (2025). In dimensions two
and three we give a proof by first and second moments of Hong's
(2023) upper bounds of orders $R^{-1}$ and $R^{-2}$, respectively.
Frei and Perkins (2016) proved the corresponding lower bounds.
For $d>6$ our argument recovers the order of the
first correction in the expansion of van der Hofstad and Sakai
(2005). Writing $B_R^{-1}$ for the corresponding order in each
dimension, we show that the probability that the origin belongs
to an infinite cluster is of order $B_R^{-1}$ when
$V(R)p=1+\theta/B_R$ for each sufficiently large fixed $\theta$.

We explore the cluster as an epidemic. A two-particle calculation
for a branching random walk bounds the expected number of infections
lost through repeated contacts in a box. The same calculation
controls the effect of the sites reached there on a group chosen
from the last generation. Spatial separation allows us to sum the
contributions from distant boxes.
\end{abstract}
\maketitle
\section{Introduction}
For a positive integer $R$ and a dimension $d$, consider independent
undirected bond percolation on $\Z^d$: distinct vertices $x,y$ are adjacent
when $|x-y|_\infty\le R$, and every edge is open with probability $p$.
Rescaling space by $1/R$ gives the range-one model on $R^{-1}\Z^d$.
Write $\mathcal C(0)$ for the open cluster of the origin. The degree
and critical probability are
\[
 V=V(R)=(2R+1)^d-1,\qquad
 p_c(R)=\inf\{p:\PP_p(|\mathcal C(0)|=\infty)>0\}.
\]
Write $\epsilon_R=V(R)p_c(R)-1$. For every fixed $d\ge2$ and $R\ge3$, set
\[
 B_R=\begin{cases}
 R,&d=2,\\R^2,&d=3,\\R^4/\log R,&d=4,\\R^d,&d\ge5.
 \end{cases}
\]
Penrose~\cite{penrose1993} proved that $V(R)p_c(R)\to1$ as $R\to\infty$.
The first correction comes from attempts to reach a site twice. In
dimensions two and three, Frei and Perkins~\cite{FreiPerkins} used the
SIR epidemic to obtain a lower bound, and Hong~\cite{HongUpper} proved
the matching upper bound. In dimensions four, five and six,
Hong~\cite{Hong2025} obtained lower bounds of order $B_R^{-1}$.
Our proof of the upper bound uses the first two moments of a
branching random walk in every dimension $d\ge2$.
\begin{theorem}\label{thm:main}
For every integer $d\ge2$ there is a constant $\theta_d>0$ such that,
for every fixed $\theta\ge\theta_d$ and $p=(1+\theta/B_R)/V$,
\begin{equation}\label{eq:survival}
 c(d,\theta)B_R^{-1}\le\PP_p(|\mathcal C(0)|=\infty)
      \le C(d,\theta)B_R^{-1}
\end{equation}
for all sufficiently large integers $R$, with constants
$0<c(d,\theta)\le C(d,\theta)<\infty$.
In particular $\epsilon_R\le\theta_d/B_R$ for all sufficiently large $R$.
\end{theorem}
For $d>6$, van der Hofstad and Sakai~\cite[Theorem 1.2, (1.18)]{vanderhofstad2005}
give the leading coefficient by the lace expansion. Their percolation
parameter for the uniform nonzero cube is $Vp$ in our notation.
See also \cite{haraSlade1990,HaraHofstadSlade2003} for the triangle
condition and critical two-point estimates in high dimensions.

For $d\ge5$ a matching lower bound in order follows already by
counting self-avoiding paths. The expected number of open paths
of this kind of length $n$ from the origin is at most
$Vp[(V-1)p]^{n-1}$. Thus $p_c(R)\ge1/(V-1)$ and
$\epsilon_R\ge1/(V-1)$. In dimensions two and three we use
Frei and Perkins~\cite[Theorem 1.2]{FreiPerkins}, and in dimension
four Hong~\cite[Theorem 1.1]{Hong2025}. Together with
Theorem~\ref{thm:main} these estimates give the following corollary.

\begin{corollary}
For every fixed integer $d\ge2$ there are $0<c_d\le C_d<\infty$
such that $c_d/B_R\le\epsilon_R\le C_d/B_R$ for all sufficiently large $R$.
\end{corollary}

\subsection{The effect of earlier infections}
Explore the open cluster as an epidemic in which an infected site
can transmit the infection for one generation and is then immune.
We wish to start with $M$ infected sites in a box and, after $t$
generations, find $M$ new infections in each of two neighboring boxes.
The difficulty in repeating this step is that a group of $M$ sites
may have to wait while the epidemic spreads elsewhere. When the group
starts, we treat the sites retained from intervening visits as immune.

For $d=2,3$, Hong~\cite{HongUpper} controls the spatial variation of
the local time of a branching random walk by exponential moments,
a discrete Tanaka formula and Garsia's lemma. A different way to
measure the influence of the past occurs in Hong's continuous-time
limit theorem for $d\ge4$~\cite[Theorem 1.1 and (2.8)]{HongMemoirs}.
There the expected number of potential hits on the initially
recovered set, scaled by the mass of a particle, tends to zero.
Hong suggests controlling this quantity at successive restarts
to use the super-Brownian limit in a survival argument.

In discrete time each lost infection costs at most a bounded
expected number of descendants at the end of a visit, since
$(Vp)^t\le e^T$ for $t\le TB_R/\theta$. Thus, if each target box
receives several times $M$ particles in the branching walk, we can
afford a small fixed fraction of $M$ losses on average over the whole
starting group. We measure the contribution of a set $H$ of immune
sites by the potential $I_t(A,H)$ in \eqref{eq:potential}, summed
over the starting sites $A$.

Two particles with a common ancestor can have many different ages.
Summing the probability of an encounter over both branch lengths
leads to
\[
 \mathfrak s_d(t)=\sum_{j=0}^{3t}(1+j)^{1-d/2}
 \asymp_d
 \begin{cases}
 (1+t)^{2-d/2},&d=2,3,\\
 \log(2+t),&d=4,\\
 1,&d\ge5.
 \end{cases}
\]
The logarithm in dimension four comes from the split pairs in
Lemma~\ref{lem:pairs}. At generation $j$, each total branch length
$2\le\ell\le j$ occurs $\lfloor\ell/2\rfloor$ times, so its
contribution to the sum is of order $\ell^{-1}$.

The time scale in the theorem satisfies $B_R \mathfrak s_d(\lfloor B_R\rfloor)
\asymp_d V$. For $M$ and $t$ of order $B_R/\theta$, encounters
within a visit cost at most $C(t+M)\mathfrak s_d(t)/V$ infections
in expectation per starting site. Write $\eta_t$ for the infections
at time $t$ and $G_t$ for all sites reached by then. Summing over
the possible times of a future hit gives the same bound for
$M^{-1}\E I_t(\eta_t,G_t)$
(Lemmas~\ref{lem:pairs} and~\ref{lem:history}). In dimensions two
and three this bound is of order $\theta^{-2}$ and $\theta^{-3/2}$,
respectively, as $R$ tends to infinity with $\theta$ fixed and then
$\theta$ increases. The common upper bound $C/\theta$ suffices
for Theorem~\ref{thm:main}.

We derive the pair estimate in Section~\ref{sec:sir} and use it in
Section~\ref{sec:history} to control the cost of earlier infections.
In Section~\ref{sec:restart} we count descendants that
reach either target box along paths confined to a larger box.
The dimension alone determines the time factor $T$, the radius $A_*$
of the larger box in units of $R\sqrt t$ and the neighborhood radius $r$.

This fixes the range of dependence in Section~\ref{sec:survival},
where we thin the good visits and retire all indices within distance
$r$ of a rejected visit. We can therefore choose the failure bound
$\rho$ small enough for oriented percolation, then $K,\Gamma,\varepsilon$
and finally $\theta_0$. For each fixed $\theta\ge\theta_0$ we take
$R$ sufficiently large.

\section{The epidemic and its branching walk}\label{sec:sir}
Let $\mathcal N_R=\{x\in\Z^d:0<|x|_\infty\le R\}$, $J_R=1_{\mathcal N_R}$
and $D=J_R/V$. Write $S_n$ for the walk with independent steps of
law $D$, starting at zero, and put
\[
 q_n(h)=\E J_R(h+S_n)=VD^{*(n+1)}(h).
\]
We use $m=Vp=1+\theta/B_R$, $1\le\theta\le B_R$, and work up to
an integer time $1\le t\le TB_R/\theta$ for fixed $T>0$. Constants
$C$ may depend on $d,T$ and may change from line to line.
Throughout this interval $m^t\le e^T$. The power sums in the
introduction give
\begin{equation}\label{eq:scale}
 \frac{\mathfrak s_d(t)}{V}\le\frac C{B_R},\qquad
 (1+t)^{2-d/2}\le C \mathfrak s_d(t).
\end{equation}

\subsection{The exploration}
Take disjoint finite sets $A,H$ with $|A|=M$. In a region
$\Lambda\subseteq\Z^d$ containing $A$, explore open paths from $A$
in $\Lambda\setminus H$. Write $\eta_j$ for the sites at open graph
distance $j$ from $A$ in this region and $G_j=\bigcup_{k\le j}\eta_k$, with $\eta_0=A$. In generation
$j$ test all bonds from $\eta_j$ to $\mathcal S_j=\Lambda\setminus(H\cup G_j)$
in a fixed order. Given the record $\F_j$ before this batch, these
bonds are independent with parameter $p$. Indeed, every earlier test
had an endpoint in a strictly earlier layer. More generally a finite
record of successive queries, each chosen from past answers, restricts
only the coordinates it records. This also holds with independent
auxiliary variables read successively, by conditioning at each query.

For $a_j(y)=\sum_{x\in\eta_j}J_R(y-x)$ the conditional infection
probability at $y\in\mathcal S_j$ is $1-(1-p)^{a_j(y)}$,
as in Hong~\cite[Section 2.1, (2.4)]{Hong2025}.
Write $g_k(p)=kp-1+(1-p)^k$. The loss from attempts at sites in
$G_j$ and from simultaneous arrivals at susceptible sites is
\[
 L_j=p\sum_{y\in G_j}a_j(y),\qquad
 Q_j=\sum_{y\in\mathcal S_j}g_{a_j(y)}(p).
\]
If $N$ has the binomial law with parameters $k,p$, then $N$
arrivals at a susceptible site yield $1_{\{N\ge1\}}$ infections. Thus
\[
 0\le g_k(p)=\E[N-1_{\{N\ge1\}}]
 =\E(N-1)_+\le\E\binom N2=\binom k2p^2.
\]
We count attempts at $H$ separately.

Start independent branching random walks at the sites of $A$.
For each particle and each direction in $\mathcal N_R$, an independent
Bernoulli trial with parameter $p$ determines whether it has a child
in that direction.
Let $Z_j$ count particles with multiplicity and let $Z_j^\Lambda$
count those whose path stays in $\Lambda$ through generation $j$.
We identify sets with their counting measures and write $|Z_j|$
for the total population.

Give each infection a representative particle. Use the actual bond
tests for its directions to susceptible sites and fresh independent
trials for every other particle and direction. At each new site keep
the first successful child of a representative. At the start of a
generation the assignment is determined by the past, so the trials
have the joint product law and
$\eta_j\le Z_j^\Lambda\le Z_j$.
See Frei and Perkins~\cite[Proposition 2.3]{FreiPerkins} and
Hong~\cite[Lemma 1.6]{HongUpper} for the branching comparison.

Let $\Delta_j=|Z_j^\Lambda|-|\eta_j|$. Given the joint history
$\mathcal G_j$ through generation $j$, the $\Delta_j$ particles of
$Z_j^\Lambda$ other than representatives have at most $m\Delta_j$
children in expectation.
Among the children of representatives born in $\Lambda$, the losses
are precisely those just counted and the attempts at $H\cap\Lambda$.
Thus
\begin{equation}\label{eq:deficit}
 \E[\Delta_{j+1}\mid\mathcal G_j]
 \le m\Delta_j+L_j+Q_j+p\sum_{h\in H}a_j(h).
\end{equation}

\subsection{Random walk estimates}
The estimates for $S_n$ below control both the encounters in
\eqref{eq:deficit} and the spread of the branching walk to neighboring boxes.
\begin{lemma}\label{lem:rw}
Fix $d\ge2$ and $T>0$. There exist $C(d,T)<\infty$ and an absolute
constant $\gamma>0$ such that the following bounds hold for every
integer $R\ge3$. For $t\ge1$ and $u>0$,
\begin{equation}\label{eq:walk-max}
 \PP(\max_{j\le t}|S_j|_\infty\ge u)
 \le4d\exp\{-u^2/(2tR^2)\}.
\end{equation}
For every $\theta\ge1$ with $B_R\ge\theta$, every integer
$0\le n\le3TB_R/\theta$, and every $h\in\Z^d$,
\begin{equation}\label{eq:walk-gaussian}
 q_n(h)\le C(d,T)(1+n)^{-d/2}
 \exp\{-\gamma|h|_\infty^2/[R^2(1+n)]\}.
\end{equation}
For $R\to\infty$ and integers $n_R\to\infty$,
\begin{equation}\label{eq:walk-clt}
 S_{n_R}/(R\sqrt{n_R})\Rightarrow N(0,I_d/3).
\end{equation}
\end{lemma}
\begin{proof}
Each coordinate has independent symmetric increments bounded by $R$.
L\'evy's maximal inequality and Hoeffding's inequality give
\[
 \PP\bigl(\max_{j\le t}|S_j^{(1)}|\ge u\bigr)
 \le 2\PP\bigl(|S_{\lfloor t\rfloor}^{(1)}|\ge u\bigr)\le4e^{-u^2/(2tR^2)}.
\]
Summing over the $d$ coordinates proves~\eqref{eq:walk-max}.

For each integer $R\ge1$, let $u_R$ be uniform on $\{-R,\ldots,R\}$.
Write $T_j$ for the sum of $j$ independent variables with law $u_R$.
For $U$ with this law, $\E U=0$, $\sigma^2=\E U^2=R(R+1)/3$ and
$\E|U|^3/\sigma^3\le3\sqrt3$. For $k\ge2$ put $n=k-1$. Conditioning
on the last step gives, for each $x\in\Z$,
\[
 (2R+1)u_R^{*k}(x)=\PP(x-R-1<T_n\le x+R).
\]
By the Berry--Esseen theorem, the distribution function
of $T_n/(\sigma\sqrt n)$ differs from the standard normal one by at
most $C_{\mathrm{BE}}\E|U|^3/(\sigma^3\sqrt n)$. Taking differences
at the two endpoints and bounding the normal density by $1/\sqrt{2\pi}$
gives
\[
 (2R+1)u_R^{*k}(x)\le
 \frac{2R+1}{\sigma\sqrt{2\pi n}}+
 \frac{2C_{\mathrm{BE}}\E|U|^3}{\sigma^3\sqrt n}
 \le \frac{C}{\sqrt n}.
\]
As $n\ge k/2$, division by $2R+1$ gives
$\|u_R^{*k}\|_\infty\le C/(R\sqrt k)$, also valid for $k=1$.
Put $U_R=u_R^{\otimes d}$. Since $D\le(1+1/V)U_R$,
\[
 \|D^{*k}\|_\infty\le(1+1/V)^k\|U_R^{*k}\|_\infty
 \le C(d,T)R^{-d}k^{-d/2}
 \quad(k\le3TB_R/\theta+1),
\]
where $B_R/V$ is bounded. Symmetry gives $q_n(h)=VD^{*(n+1)}(h)$,
proving the uniform bound. For $n\ge2$, let $a=\lfloor n/2\rfloor$,
$b=n-a$ and write $S_n=S_a+S'_b$ with independent summands.
When $|h|_\infty>4R\sqrt n\ge4R$, a hit $h+S_n\in\mathcal N_R$ requires
$|S_n|_\infty\ge |h|_\infty-R>3|h|_\infty/4$, so at least one
summand has norm at least $u=3|h|_\infty/8$. Conditioning on each summand in turn and using
\eqref{eq:walk-max} with $n/3\le a,b\le n$, we obtain
\begin{align*}
 q_n(h)&\le\PP(|S_a|_\infty\ge u)\sup_z q_b(z)
         +\PP(|S'_b|_\infty\ge u)\sup_z q_a(z)\\
 &\le C n^{-d/2}e^{-u^2/(2nR^2)}
 = C n^{-d/2}\exp\{-9|h|_\infty^2/(128nR^2)\}.
\end{align*}
Since $n<1+n\le2n$, this gives \eqref{eq:walk-gaussian}
with $\gamma=9/128$.
For $|h|_\infty\le4R\sqrt n$ the exponential
factor is bounded below by a positive constant. For $n\in\{0,1\}$ use
$q_n(h)\le1$ and its support $|h|_\infty\le(n+1)R$.

The normalized step is bounded and has covariance
$\sigma_R^2I_d$, where
$\sigma_R^2=((2R+1)^d/V)(R+1)/(3R)\to1/3$.
The triangular-array Lindeberg theorem gives~\eqref{eq:walk-clt}.
\end{proof}

\subsection{Pairs of particles}
\begin{figure}[!htbp]
\centering
\begin{tikzpicture}[x=1cm,y=1cm,font=\footnotesize,
  particle/.style={circle,fill,inner sep=1.35pt},
  contact/.style={densely dashed,thin},
  panel label/.style={anchor=base,inner sep=0pt}]
 \node[particle,label=left:$a$] (aroot) at (0,0) {};
 \node[particle,label=left:$k$] (ak) at (0,1.08) {};
 \node[particle,label=left:$j$] (aj) at (0,1.94) {};
 \draw (aroot) -- (ak) -- (aj);
 \draw[contact] (ak) to[bend right=40] (aj);
 \node[panel label] at (0,-.58) {Ancestor pair};
 \node[panel label] at (0,-.98) {$u=j-k$};

 \begin{scope}[xshift=3.15cm]
  \node[particle,label=left:$a$] (root) at (0,0) {};
  \node[particle,label=left:$r$] (split) at (0,.45) {};
  \node[particle,label=left:$k$] (sk) at (-.56,1.08) {};
  \node[particle,label=right:$j$] (sj) at (.59,1.94) {};
  \draw (root) -- (split) -- (sk) (split) -- (sj);
  \draw[contact] (sk) -- (sj);
  \node[panel label] at (0,-.58) {Split pair};
  \node[panel label] at (0,-.98) {$\ell=(j-r)+(k-r)$};
 \end{scope}

 \begin{scope}[xshift=6.25cm]
  \node[particle,label=left:$a$] (ra) at (-.52,0) {};
  \node[particle,label=right:$a'$] (rb) at (.52,0) {};
  \node[particle,label=left:$k$] (dk) at (-.52,1.08) {};
  \node[particle,label=right:$j$] (dj) at (.52,1.94) {};
  \draw (ra) -- (dk) (rb) -- (dj);
  \draw[contact] (dk) -- (dj);
  \node[panel label] at (0,-.58) {Distinct roots};
  \node[panel label] at (0,-.98) {$a\ne a'$};
 \end{scope}

 \begin{scope}[xshift=9.85cm]
  \node at (-.78,1.99) {infected};
  \node at (.91,1.99) {susceptible};
  \node[particle,label=left:$x_1$] (x1) at (-.73,1.55) {};
  \node[particle,label=left:$x_2$] (x2) at (-.73,.23) {};
  \node[circle,draw,inner sep=2pt,label=right:$y$] (target) at (.88,.89) {};
  \draw[->,>=stealth,semithick] (x1) -- node[midway,above] {$p$} (target);
  \draw[->,>=stealth,semithick] (x2) -- node[midway,below] {$p$} (target);
  \node[panel label] at (0,-.58) {Merger loss $Q_j$};
  \node[panel label] at (0,-.98) {$a_j(y)=2:\quad g_2(p)=p^2$};
 \end{scope}
\end{tikzpicture}
\caption{The first three diagrams show the genealogies in the bound for
$L_j$. Solid branches trace ancestry upwards. Dashes mark the pair tested
for range-$R$ adjacency. After a split at $r$, the branch lengths sum to $\ell=u+2(k-r)$, giving the
logarithmic collision sum in dimension four. In the last diagram
$x_1,x_2\in\eta_j$ are the only infected neighbors of $y\in\mathcal S_j$.
When both bonds open, two successes yield one new infection at time
$j+1$. The resulting expected loss at $y$, conditional on $\F_j$,
is $p^2$.}
\label{fig:genealogy}
\end{figure}
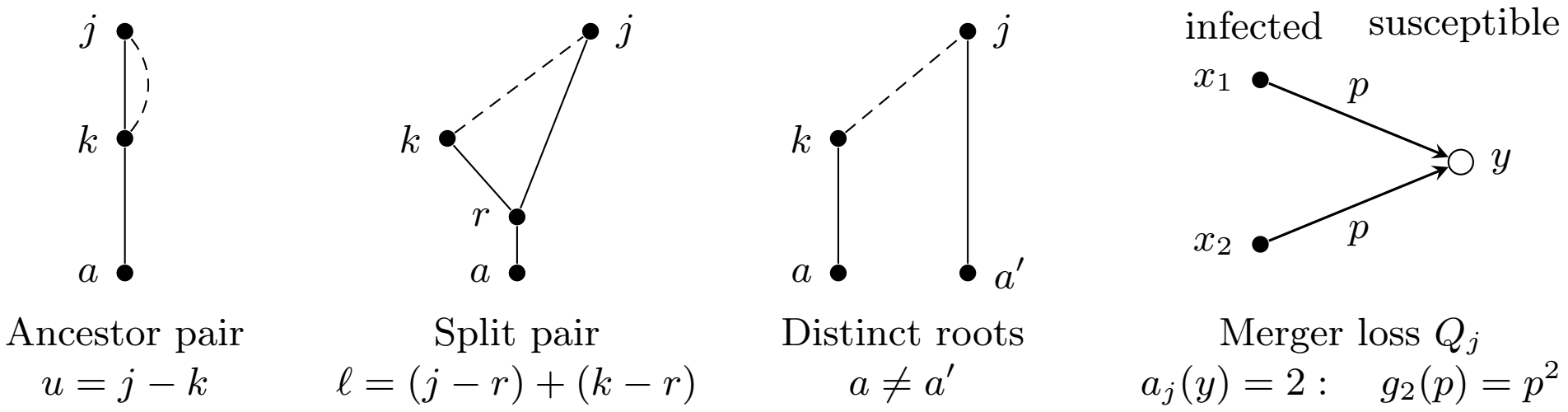

Let $s=d/2$ and $f(i)=(1+i)^{-s}$. For $0\le k\le j\le t$ and
$0\le b\le t$ define
\[
 P_{j,k}(b)=\E\sum_{x,y}Z_j(x)Z_k(y)q_b(x-y).
\]
The extra $b$ steps allow us to count both encounters during a
visit and potential encounters after it. Figure~\ref{fig:genealogy}
shows the three possible relationships between the particles.

\begin{lemma}\label{lem:pairs}
Let the branching walk start from $M$ sites. For $1\le\theta\le B_R$,
$1\le t\le TB_R/\theta$, $0\le k\le j\le t$ and $0\le b\le t$,
the following bounds hold uniformly in the starting sites,
with $C=C(d,T)$.
\begin{align}
 P_{j,k}(b)\le C\bigg[&M f(b+j-k)
 + M\sum_{r=0}^{k-1}f(b+j+k-2r)\notag\\
 &+M(M-1) f(b+j+k)\bigg].\label{eq:pairs}
\end{align}
Consequently
\begin{equation}\label{eq:sum}
 \sum_{k=0}^j P_{j,k}(b)
 \le C\big[M \mathfrak s_d(j)+M(M-1)(1+j)^{1-s}\big].
\end{equation}
\end{lemma}

\begin{proof}
A path of length $l$ has expected weight $m^l$ times its walk
probability, since $pJ_R=mD$. Also $\E q_b(h+S_l)=q_{b+l}(h)$.
For two independent paths the difference of their displacements
has the law of a walk run for the sum of their lengths. For paths
from the same root the common part cancels. When the particle at
depth $k$ is an ancestor of the one at $j$ (possibly the same
particle), this leaves $j-k$ steps. A split at depth $r<k$ leaves
$(j-r)+(k-r)$ steps. The two distinct directions at the split
have joint success probability $p^2$. Including the equal directions
with the same weight gives an upper bound. Hence
\begin{align*}
 P_{j,k}(b)
 &\le M m^j q_{b+j-k}(0)
    + M\sum_{r<k}m^{j+k-r}q_{b+j+k-2r}(0)\\
 &\quad +m^{j+k}\sum_{\substack{a,a'\in A\\a\ne a'}}
                 q_{b+j+k}(a-a').
\end{align*}
This is the two-particle calculation of the branching moment
formula, cf.~\cite{HarrisRoberts}. Since $m^{j+k}\le e^{2T}$ and
$b+j+k\le3t$, Lemma~\ref{lem:rw} gives \eqref{eq:pairs}.

For the split term put $u=j-k$ and $v=k-r$. At most $\ell+1$
pairs give $u+2v=\ell$, so
\begin{align*}
 \sum_{k=0}^j\sum_{r<k}f(b+j+k-2r)
 &=\sum_{u=0}^j\sum_{v=1}^{j-u}f(b+u+2v)\\
 &\le\sum_{\ell=0}^{2j}(1+\ell)f(\ell)\le\mathfrak s_d(j).
\end{align*}
For $2\le\ell\le j$ there are exactly $\lfloor\ell/2\rfloor$
such pairs. Thus for $b=0$ and $d=4$ the part of the sum with
$\ell\le j$ is $\sum_{\ell=2}^j\lfloor\ell/2\rfloor(1+\ell)^{-2}$,
which grows logarithmically.
The other terms in \eqref{eq:sum} follow from
\[
 \sum_{k=0}^j f(b+j-k)\le\sum_{u=0}^j f(u)\le\mathfrak s_d(j),
 \qquad
 \sum_{k=0}^j f(b+j+k)\le(j+1)f(j).\qedhere
\]
\end{proof}

\subsection{Counting lost infections}
Use $\eta_j\le Z_j$, $G_j\le\sum_{k\le j}Z_k$ and $J_R=q_0$ to get
\[
 \E L_j
 \le p\sum_{k=0}^j\E\sum_{x,y}Z_j(x)Z_k(y)J_R(y-x)
 =p\sum_{k=0}^j P_{j,k}(0).
\]
For simultaneous arrivals, sum first over the common neighbors
of the two parents. Since
$\sum_y J_R(y-x)J_R(y-x')=Vq_1(x-x')$, we obtain
\begin{align*}
 \E Q_j
 &\le p^2\E\sum_{y\in\mathcal S_j}\binom{a_j(y)}2\\
 &\le\frac{p^2}{2}\E\sum_{x,x'}Z_j(x)Z_j(x')
                    \sum_y J_R(y-x)J_R(y-x')
 =\frac{p^2 V}{2}P_{j,j}(1).
\end{align*}
Apply \eqref{eq:sum} at $b=0,1$ and use $pV=m\le2$. For every
$\Lambda,H$ this gives
\begin{align}
 \sum_{j<t}\E(L_j+Q_j)
 &\le \frac{CM}{V}\left[\sum_{j<t}\mathfrak s_d(j)
                   +M\sum_{j<t}(1+j)^{1-s}\right]\notag\\
 &\le C M(t+M)\mathfrak s_d(t)/V .\label{eq:internal}
\end{align}

\section{The cost of past infections}\label{sec:history}
For finite counting measures $F,G$ define
\begin{equation}\label{eq:potential}
 W_t(z)=p\sum_{b=0}^{t-1}q_b(z),\qquad
 I_t(F,G)=\sum_{x,y}F(x)G(y)W_t(x-y).
\end{equation}
The two measures may overlap. In the free branching walk from $A$
the expected number of births in $H$ in generations $1$ through $t$
is
\[
 p\sum_{a\in A,h\in H}\sum_{j<t}m^j q_j(a-h).
\]
This lies between $I_t(A,H)$ and $m^{t-1}I_t(A,H)$.
In particular,
\[
 p\,\E\sum_{h\in H}a_j(h)
 \le p m^j\sum_{a\in A,h\in H}q_j(a-h).
\]
A birth lost in generation $j+1$ costs at most $m^{t-1-j}$
descendants in expectation at time $t$. Iterating \eqref{eq:deficit}
from $\Delta_0=0$ gives
\begin{align*}
 \E\Delta_t
 &\le\sum_{j<t}m^{t-1-j}
 \left[\E(L_j+Q_j)+p\,\E\sum_{h\in H}a_j(h)\right]\\
 &\le e^T\sum_{j<t}\E(L_j+Q_j)
  +p\sum_{a\in A,h\in H}\sum_{j<t}m^{t-1-j}m^j q_j(a-h).
\end{align*}
The last sum equals $m^{t-1}I_t(A,H)$. By \eqref{eq:internal}
and \eqref{eq:scale},
\begin{equation}\label{eq:initial-deficit}
 \E\big[|Z_t^\Lambda|-|\eta_t|\big]\le
 C M(t+M)/B_R + m^{t-1}I_t(A,H).
\end{equation}

\subsection{The cost to a future group}
There are two ways in which the sites discovered during the present
visit enter a later exploration. A new group will be chosen from
$\eta_t$, whereas a group already waiting was fixed before the visit.

\begin{lemma}\label{lem:history}
For the exploration of Section~\ref{sec:sir} with $|A|=M$,
$1\le\theta\le B_R$ and $1\le t\le TB_R/\theta$, the following
bounds hold for every fixed finite set $F$, with $C=C(d,T)$.
\begin{align}
 \E I_t(\eta_t,G_t)&\le CM(t+M)/B_R,\label{eq:new}\\
 \E I_t(F,G_t)&\le C|F|M/B_R .\label{eq:wait}
\end{align}
\end{lemma}
\begin{proof}
Bound $\eta_t$ by $Z_t$ and $G_t$ by $\sum_{k\le t}Z_k$.
For the new group, \eqref{eq:sum} and \eqref{eq:scale} give
\begin{align*}
 \E I_t(\eta_t,G_t)
 &\le p\sum_{b<t}\sum_{k\le t} P_{t,k}(b)\\
 &\le CpM\big[t\mathfrak s_d(t)+M t(1+t)^{1-s}\big]\\
 &\le C M(t+M)\mathfrak s_d(t)/V\le C M(t+M)/B_R .
\end{align*}
For a waiting group, the first moment suffices. There are at most
$i+1$ choices of $b,k$ with $b+k=i$, whence
\begin{align*}
 \E I_t(F,G_t)
 &\le p\sum_{x\in F,a\in A}\sum_{k=0}^t\sum_{b<t}m^k q_{b+k}(x-a)\\
 &\le Cp|F|M\sum_{i=0}^{2t-1}(1+i)^{1-s}
 \le C|F|M/B_R .\qedhere
\end{align*}
\end{proof}

More sharply, at fixed $T,K$, take $t=\lfloor TB_R/\theta\rfloor$ and
$M=\lceil KB_R/\theta\rceil$. For $d=2,3$, keeping $\mathfrak s_d(t)$ until the last step gives
\[
 \frac{\E I_t(\eta_t,G_t)}M
 \le C\frac{(t+M)\mathfrak s_d(t)}V
 \le C_{d,T,K}\frac{(B_R/\theta)^{3-d/2}}{V}
 \le C'_{d,T,K}
 \begin{cases}
  \theta^{-2},&d=2,\\
  \theta^{-3/2},&d=3.
 \end{cases}
\]
Indeed $B_R^2=R^2$ in dimension two and $B_R^{3/2}=R^3$ in
dimension three. Taking $\theta$ large makes the expected cost
per starting site small in either dimension.

\subsection{The contribution from distant boxes}
Section~\ref{sec:restart} confines each visit to a box and limits the
number of sites retained. This allows us to sum \eqref{eq:walk-gaussian}
over distant boxes, however many visits have taken place.
Put $L=R\sqrt t$. For $v\in\Z^2$ identify $v$ with
$(v_1,v_2,0,\ldots,0)\in\Z^d$ and write
\[
 z_v=3Lv,\qquad
 \mathcal B_v=\{x\in\Z^d:|x-z_v|_\infty\le L\},\qquad
 \Lambda_v=\{x\in\Z^d:|x-z_v|_\infty\le A_* L\}.
\]
The spacing $3L$ keeps the small boxes disjoint even for real centers. Fix
$A_*>4$ and $r=\lceil(A_*+2)/3\rceil$. The stopping rule
with $\Gamma\ge1$ retains at most $\Gamma M(t+1)\le2\Gamma Mt$ sites.
Consider any finite family of records $G(u)\subseteq\Lambda_u$ at
distinct indices with $|G(u)|\le2\Gamma Mt$, and put
\[
 H_*=\bigcup_u G(u),\qquad
 H_{\mathrm{far}}(v)=\bigcup_{|u-v|_\infty>r}G(u).
\]

\begin{figure}[htbp]
\centering
\begin{tikzpicture}[font=\footnotesize,
  seed/.style={draw,fill=black!12,line width=.6pt},
  outerbox/.style={draw,dashed,line width=.55pt},
  guide/.style={densely dotted,thin}]
\begin{scope}[x=.35cm,y=.35cm]
 \draw[outerbox] (-5,-5) rectangle (5,5);
 \node[below right] at (-5,5) {$\Lambda_v$};
 \draw[seed] (-1,-1) rectangle (1,1);
 \draw[seed] (2,-1) rectangle (4,1);
 \draw[seed] (-1,2) rectangle (1,4);
 \node[left] at (-1,0) {$\mathcal B_v$};
 \draw[->,semithick] (.12,0)--(2.9,0);
 \draw[->,semithick] (0,.12)--(0,2.9);
 \fill (0,0) circle (1.1pt);
 \draw[guide] (0,-1)--(0,-4.5) (3,-1)--(3,-2.4);
 \draw[<->] (0,-2)--node[below]{$3L$}(3,-2);
 \draw[<->] (-5,-4)--node[above]{$A_*L$}(0,-4);
 \draw[guide] (1,2)--(2.4,2) (1,3)--(2.4,3);
 \draw[->] (2.1,1.2)--(2.1,2);
 \draw[->] (2.1,3.8)--(2.1,3);
 \node at (2.1,2.5) {$L$};
\end{scope}
\begin{scope}[xshift=2.25cm,x=.25cm,y=.25cm]
 \draw[seed] (0,-1) rectangle (2,1);
 \draw[outerbox] (8,-5) rectangle (18,5);
 \draw[guide] (1,2.9)--(1,6.2) (13,-3.1)--(13,6.2) (2,-1)--(2,-3.1);
 \draw[<->] (1,5.95)--node[above]{$3kL$}(13,5.95);
 \draw[<->] (2,-2.45)--node[below]{$b_kL$}(8,-2.45);
 \draw[<->] (8,-2.45)--node[below]{$A_*L$}(13,-2.45);
 \fill (1,0) circle (1.15pt) (13,0) circle (1.15pt);
 \node[above] at (1,1) {$\mathcal B_v$};
 \node[below left] at (18,5) {$\Lambda_u$};
 \foreach \i/\j in {9.1/.6,9.7/1.5,10.7/.8,11.2/1.6,11.8/.35}
   \fill (\i,\j) circle (.95pt);
 \node at (10.7,3) {$G(u)$};
\end{scope}
\begin{scope}[xshift=9.28cm,x=.4cm,y=.4cm]
 \fill[black!7] (-3,-3) rectangle (3,3);
 \draw[dashed] (-3,-3) rectangle (3,3);
 \draw[thin] (-4,-4) rectangle (4,4);
 \foreach \i in {-4,...,4}
   \fill (\i,-4) circle (1.15pt) (\i,4) circle (1.15pt);
 \foreach \i in {-3,...,3}
   \fill (-4,\i) circle (1.15pt) (4,\i) circle (1.15pt);
 \fill (0,0) circle (1.3pt);
 \node[below] at (0,0) {$v$};
 \node[right] at (4,0) {$u$};
 \draw[<->] (0,.75)--node[above]{$k$}(4,.75);
\end{scope}
\node at (0,-2.18) {(a) Two targets};
\node at (4.5,-2.18) {(b) A distant record};
\node at (9.28,-2.18) {(c) $8k$ indices};
\end{tikzpicture}
\caption{Box geometry for $A_*=5$, $r=3$ and $u=v+4e_1$.
In (a) the arrows point to the two target centers.
In (b) the distance between $\mathcal B_v$ and $\Lambda_u$ is at least
$b_kL=(3k-A_*-1)L$. In (c) the dots mark the $8k$ indices at distance
$k=4$ from $v$ and the shading marks those within distance $r$.}
\label{fig:box-geometry}
\end{figure}
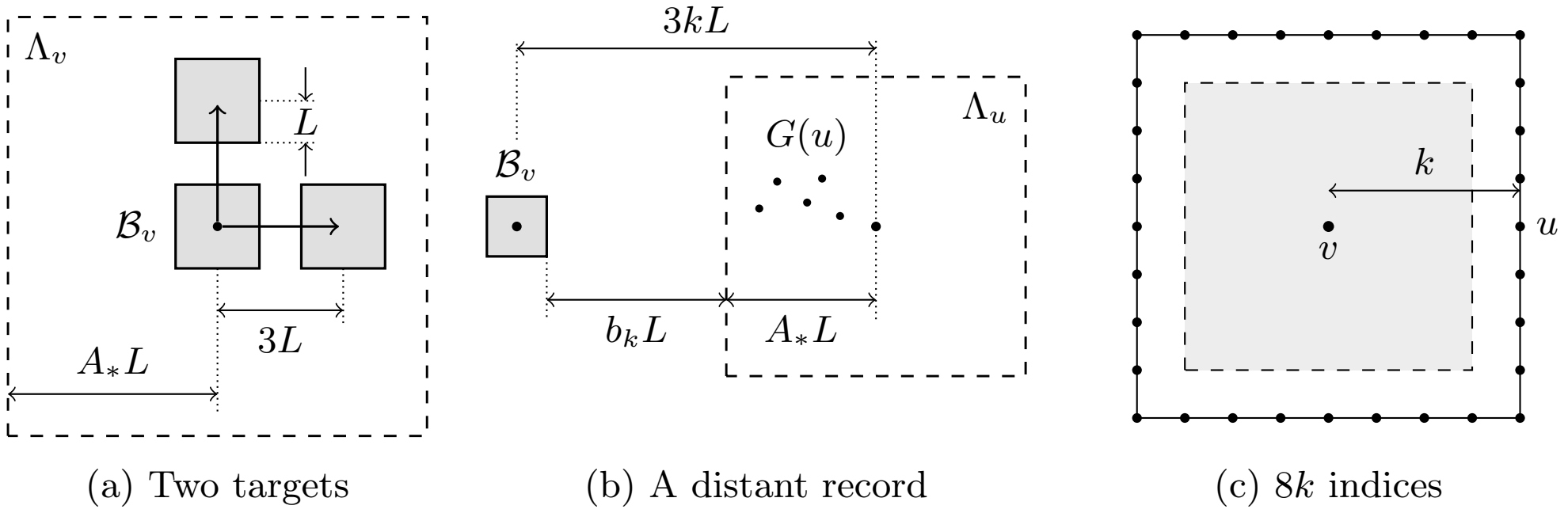

For a waiting group in $\mathcal B_v$ we use the distance to the
boxes contributing to $H_{\mathrm{far}}(v)$. For the terminal
population of a branching walk from the same box, the $t$ steps
already taken by each particle allow us to include nearby records
as well.

\begin{lemma}\label{lem:packed}
Let $1\le\theta\le B_R$ and $1\le t\le TB_R/\theta$. Fix records
$G(u)\subseteq\Lambda_u$ of size at most $2\Gamma Mt$ at distinct
indices as above. For the free branching walk from $M$ sites
$A\subseteq\mathcal B_v$ we have
\begin{equation}\label{eq:packed}
 I_t(A,H_{\mathrm{far}}(v))+\E I_t(Z_t,H_*)
 \le C\Gamma M^2 t^{2-s}/V \le C'\Gamma M^2/B_R .
\end{equation}
The constants depend only on $d,T,A_*$ and are uniform in the
number of visits.
\end{lemma}
\begin{proof}
For $a\in A$, $y\in G(u)$ and $k=|u-v|_\infty$, the distance
$|a-y|_\infty$ is at least $b_k L$, with $b_k=(3k-A_*-1)_+$,
since along a coordinate attaining $k$ the centers are $3kL$
apart and the two half-widths sum to $(A_*+1)L$
(Figure~\ref{fig:box-geometry}(b)). By \eqref{eq:walk-gaussian},
\[
 \sum_{i<t}q_{t+i}(a-y)\le C t^{1-s}e^{-c b_k^2}.
\]
For $k>r$ we have $b_k\ge1$. With $x_i=t/(1+i)\ge1$ the
unshifted sum satisfies
\[
 \sum_{i<t}q_i(a-y)
 \le Ct^{-s}\sum_{i<t}x_i^s e^{-\gamma b_k^2 x_i}
 \le Ct^{1-s} e^{-\gamma b_k^2/2},
\]
since $\sup_{x\ge1}x^s e^{-\gamma x/2}<\infty$.
For the terminal population the first moment shifts time by $t$,
\[
 \E I_t(Z_t,H_*)=p m^t\sum_{a\in A,y\in H_*}\sum_{i<t}q_{t+i}(a-y).
\]
The square shell at distance $k\ge1$ contains
$(2k+1)^2-(2k-1)^2=8k$ indices (Figure~\ref{fig:box-geometry}(c)).
At distance zero there is just one.
Using $|G(u)|\le2\Gamma Mt$ for each index gives
\begin{align*}
 I_t(A,H_{\mathrm{far}}(v))+\E I_t(Z_t,H_*)
 &\le CpM(2\Gamma Mt)t^{1-s}
        \left(1+\sum_{k\ge1}8k e^{-c b_k^2}\right)\\
 &\le C\Gamma M^2 t^{2-s}/V .
\end{align*}
Now use $t^{2-s}\le C\mathfrak s_d(t)$ and \eqref{eq:scale}.
\end{proof}

\section{Growth in two neighboring boxes}\label{sec:restart}
Start from $M$ sites $A\subseteq\mathcal B_v$, with a finite
immune set $H$ disjoint from $A$. We wish to reach both
$\mathcal B_{v+e_1}$ and $\mathcal B_{v+e_2}$, where $e_1,e_2$ are
the coordinate vectors in $\Z^2$. Both boxes lie in $\Lambda_v$
since $3L+L<A_*L$ (Figure~\ref{fig:box-geometry}(a)).
We first count particles of
the branching walk which stay in $\Lambda_v$. The probability
of reaching either box along such a path can be bounded below
before we choose the size of the starting group.

\begin{lemma}\label{lem:inside}
There are constants $T>0$ and $A_*>4$ depending only on $d$
such that, for fixed $\theta\ge1$, $K\ge1$ and
\begin{equation}\label{eq:parameters}
 t=\lfloor TB_R/\theta\rfloor,\qquad M=\lceil KB_R/\theta\rceil ,
\end{equation}
the following holds for all sufficiently large $R$, uniformly in $v,A$.
For $i=1,2$, $Y_i=Z_t^{\Lambda_v}(\mathcal B_{v+e_i})$ satisfies
\[
 \E Y_i\ge4M,\qquad \operatorname{Var} Y_i\le C M B_R/\theta,
 \qquad \PP(\min(Y_1,Y_2)<3M)\le C/K .
\]
\end{lemma}
\begin{proof}
For $x\in\mathcal B_v$ choose $g\in\{-1,0,1\}^d$ within distance
$1/2$ of $(x-z_v)/L$ in the maximum norm. If $S_t/L$ belongs to
$3e_i-g+(-1/2,1/2)^d$, then $x+S_t\in\mathcal B_{v+e_i}$.
Let $\pi_0$ be half the smallest $N(0,I_d/3)$ probability of these
finitely many open cubes. For any fixed $T>0$ and $\theta\ge1$, $t\to\infty$ as $R\to\infty$, so
\eqref{eq:walk-clt} gives a lower bound $\pi_0$ for all these walk
probabilities once $R$ is large.

Choose $A_*>4$ so that $4d e^{-(A_*-1)^2/2}\le\pi_0/2$ and
take $T=\log(16/\pi_0)$. By \eqref{eq:walk-max} and the expected
number of particles following a prescribed path,
\begin{align*}
 \E Y_i
 &=m^t\sum_{x\in A}\PP\{x+S_t\in\mathcal B_{v+e_i},\
                     x+S_j\in\Lambda_v\text{ for }0\le j\le t\}\\
 &\ge M m^t(\pi_0-4d e^{-(A_*-1)^2/2})\ge4M ,
\end{align*}
since $m^t\to e^T$.

Let $N_j$ be the unrestricted population from one root. Since
$N_{j+1}$ given $N_j$ is binomial with parameters $VN_j,p$,
\[
 \E N_{j+1}^2=m^2\E N_j^2+m(1-p)\E N_j
             =m^2\E N_j^2+(1-p)m^{j+1}.
\]
Starting at $N_0=1$ we obtain
\begin{align*}
 \E N_t^2
 &=m^{2t}+(1-p)\sum_{j=0}^{t-1}m^{2(t-1-j)}m^{j+1}\\
 &=m^{2t}+(1-p)m^t\frac{m^t-1}{m-1}
 \le 2e^{2T} B_R/\theta .
\end{align*}
Write $Y_{i,x}$ for the contribution of the root $x$ to $Y_i$.
The families are independent and each contribution is bounded by
its family size. Thus
\begin{align*}
 \operatorname{Var}Y_i
 &=\sum_{x\in A}\operatorname{Var}Y_{i,x}
 \le M\E N_t^2\le CM B_R/\theta,\\
 \PP(\min_iY_i<3M)
 &\le\sum_{i=1}^2\frac{\operatorname{Var}Y_i}{(\E Y_i-3M)^2}
 \le \frac{C B_R}{M\theta}\le\frac C K .\qedhere
\end{align*}
\end{proof}

\subsection{Stopping a visit}
Keep $T,A_*,r$ fixed from now on. Explore in $\Lambda_v\setminus H$
for at most $t$ generations, starting with $A$. After each batch of
queries, count the sites discovered so far, including the new layer.
If this count exceeds $\Gamma M(t+1)$, $\Gamma\ge1$, stop the visit
and discard the new layer. Otherwise retain the layer and continue
until time $t$. An empty layer gives empty layers thereafter.
Let $G$ be the set of retained discoveries including $A$, and let
$O$ be the terminal layer at $t$, taken to be empty on overflow.
Then
\[
 |G|\le\Gamma M(t+1)\le 2\Gamma Mt.
\]
All decisions through a completed batch use only its answers and
the preceding record. Even in a discarded batch every tested edge has a parent in
$G\setminus O$. The stopped record determines $G,O$ and whether
the visit overflows, including overflow in the last batch.

For the estimates, continue the exploration in the same graph
to time $t$ without imposing the cap. Up to the first overflow
the queries coincide, so $G\subseteq G_t$ and $O\subseteq\eta_t$.
On overflow the uncapped exploration has discovered more than
$\Gamma M(t+1)$ sites by time $t$. Hence
\[
 \PP(\text{overflow})
 \le\frac{\E|G_t|}{\Gamma M(t+1)}
 \le\frac{M\sum_{j=0}^t m^j}{\Gamma M(t+1)}
 \le\frac{e^T}{\Gamma}.
\]
If $I_t(A,H)\le\varepsilon M$, then \eqref{eq:initial-deficit} gives
\[
 \PP(\Delta_t>M)\le\frac{\E\Delta_t}{M}
 \le C\frac{t+M}{B_R}+e^T\varepsilon
 \le C\left(\frac{T+K+1}{\theta}+\varepsilon\right).
\]
Off the overflow event $O=\eta_t$, so
$|O\cap\mathcal B_{v+e_i}|\ge Y_i-\Delta_t$ for $i=1,2$. Hence
\[
 \left\{\min_{i=1,2}|O\cap\mathcal B_{v+e_i}|<2M\right\}
 \subseteq \{\text{overflow}\}\cup\{\Delta_t>M\}
             \cup\left\{\min_{i=1,2}Y_i<3M\right\}.
\]
The preceding bounds and Lemma~\ref{lem:inside} give
\begin{equation}\label{eq:growth}
 \PP\left(\min_{i=1,2}|O\cap\mathcal B_{v+e_i}|<2M\right)
 \le C\left(\frac1K+\frac1\Gamma+\varepsilon+
                  \frac{T+K+1}{\theta}\right).
\end{equation}
The constants in this bound depend only on $d$ since $T$ and
$A_*$ have already been fixed.

\subsection{Admissible groups and good visits}
Write $\mathcal N(v)=\{u\in\Z^2:|u-v|_\infty\le r\}$,
$D_{\mathrm{nb}}=(2r+1)^2$ and $\beta=\varepsilon/(4D_{\mathrm{nb}})$.
Let $\mathcal K$ be the union of the records retained from earlier
visits, as in Lemma~\ref{lem:packed}, with $\mathcal K=A$ at the
first visit. Take $A\subseteq\mathcal K$ and
$H=\mathcal K\setminus A$. At some indices $w\ne v$ a group
$R_w\subseteq\mathcal K\cap\mathcal B_w$ of $M$ sites is waiting.
While \eqref{eq:growth} bounds the probability of falling short of
$2M$ sites in either box, $M$ sites suffice to start a new group.
Call the visit good if it finishes with at least $M$ terminal sites
in each target box and
\begin{align}
 I_t(O,\mathcal K\cup G)&\le\varepsilon M/4,\label{eq:birth}\\
 I_t(R_w,G)&\le\beta M
       \quad\text{for each waiting }w\in\mathcal N(v).\label{eq:near}
\end{align}
By \eqref{eq:birth} any $M$ output sites in either target box have
potential at most $\varepsilon M/4$ at birth. If each nearby index
is visited at most once and all nearby visits during the wait are good,
their total contribution is at most $D_{\mathrm{nb}}\beta M=\varepsilon M/4$
by \eqref{eq:near}. With the choice of parameters in the following
proposition, the distant boxes contribute at most $\varepsilon M/4$
by \eqref{eq:far}, giving at most $3\varepsilon M/4$ in all.

\begin{proposition}\label{prop:visit}
Fix $T,A_*$ as in Lemma~\ref{lem:inside} and take $t,M$ as in
\eqref{eq:parameters}.
For each $\rho\in(0,1)$ we can choose $K,\Gamma\ge1$,
$\varepsilon>0$ and $\theta_0\ge1$ with the following property.
For every fixed $\theta\ge\theta_0$ and all sufficiently large $R$,
let $\mathcal K$ and the waiting groups be as above. Start a visit
from $M$ sites $A\subseteq\mathcal K\cap\mathcal B_v$ with
$H=\mathcal K\setminus A$. If $I_t(A,H)\le\varepsilon M$,
the visit is good with conditional
probability at least $1-\rho$, provided that, given the past,
the bonds with both endpoints outside $H$ have their original product law.
Moreover for every group $F\subseteq\mathcal B_w$ of size $M$
and any records satisfying Lemma~\ref{lem:packed},
\begin{equation}\label{eq:far}
 I_t(F,H_{\mathrm{far}}(w))\le\varepsilon M/4 .
\end{equation}
All starting sites, records and waiting groups are fixed by the past.
The estimates are uniform over these choices.
\end{proposition}
\begin{proof}
Let $\mathscr H$ denote the history just before the visit.
The conditional product law allows us to use the uncapped
exploration from $A$ with the given immune set $H$.
Since $O\subseteq\eta_t$ and $G\subseteq G_t$, after the initial visit
we have
\begin{align*}
 \E[I_t(O,\mathcal K\cup G)\mid\mathscr H]
 &\le \E[I_t(\eta_t,G_t)\mid\mathscr H]
       +\E[I_t(Z_t,\mathcal K)\mid\mathscr H]\\
 &\le CM(t+M)/B_R+C\Gamma M^2/B_R .
\end{align*}
The first term is bounded by \eqref{eq:new}. The earlier records
are fixed given $\mathscr H$, so \eqref{eq:packed} applies to the
second term. At the initial visit $\mathcal K=A\subseteq G$ and
the first term alone suffices.

All probabilities and expectations below are conditional on $\mathscr H$.
Let $\mathcal W_v$ consist of the waiting indices in $\mathcal N(v)$
other than $v$. By \eqref{eq:wait}, $\E I_t(R_w,G)\le CM^2/B_R$
for $w\in\mathcal W_v$. Since $|\mathcal W_v|\le D_{\mathrm{nb}}$
and $\beta=\varepsilon/(4D_{\mathrm{nb}})$, Markov's inequality gives
\begin{align*}
 \PP\{\eqref{eq:birth}\text{ or }\eqref{eq:near}\text{ fails}\}
 &\le\frac{4\E I_t(O,\mathcal K\cup G)}{\varepsilon M}
       +\sum_{w\in\mathcal W_v}\frac{\E I_t(R_w,G)}{\beta M}\\
 &\le\frac{C}{\varepsilon B_R}
       \big[t+(1+\Gamma+D_{\mathrm{nb}}^2)M\big]\\
 &\le\frac{C}{\varepsilon\theta}
       \big[T+(1+\Gamma+D_{\mathrm{nb}}^2)(K+1)\big].
\end{align*}
For \eqref{eq:far} we use \eqref{eq:packed} directly,
\[
 \frac{I_t(F,H_{\mathrm{far}}(w))}{M}
 \le C\Gamma\frac M{B_R}\le\frac{C\Gamma(K+1)}{\theta}.
\]

Choose $K,\Gamma$ large and $\varepsilon$ small so that the first
three terms of \eqref{eq:growth}, including their constant, sum
to less than $\rho/2$. Now increase $\theta_0$ to obtain
\eqref{eq:far} and make the remaining failure bounds sum to less
than $\rho/2$. For fixed $\theta\ge\theta_0$ take $R$ large enough
for Lemma~\ref{lem:inside} and \eqref{eq:parameters}.
\end{proof}

\section{Survival}\label{sec:survival}
Put $\Z_+=\{0,1,2,\ldots\}$. We use the quadrant
$\mathcal L=\Z_+^2$ with origin $o=(0,0)$ and
arrows from $v$ to $v+e_1,v+e_2$. Enumerate the sites as
$v(1),v(2),\ldots$ in lexicographic order of $(v_1+v_2,v_1)$.
Fix $\rho\in(0,1)$ for now
and take the parameters of Proposition~\ref{prop:visit}.
For large $R$ the box $\mathcal B_o$ contains order $(R\sqrt t)^d$
sites and $M/(R\sqrt t)^d\to0$ since $d\ge2$. Choose any deterministic
$M$ of them as the initial group $A_0$.

\subsection{Visits and retirement}
Begin with $\mathcal K=A_0$ and just the group $R_o=A_0$ waiting.
Take independent uniforms $U_v$ on $[0,1)$, $v\in\Z^2$, independent
of the bonds. Consider the sites in the order above. By the time
we come to $v$, all its parents have been considered. If no group
is waiting there, none can arrive later. In this case put
$X_v=1_{\{U_v<1-\rho\}}$ and pass to the next site.

Let $\mathscr H_n$ be the $\sigma$-field generated by the bond tests
and uniforms read through $v(n)$, with $\mathscr H_0$ trivial.
If a group is waiting at $v=v(n)$, take $A=R_v$ and
$H=\mathcal K\setminus A$. Write $\pi_v$ for the probability of a
good visit given $\mathscr H_{n-1}$. Explore from $A$
as in Section~\ref{sec:restart}. At the end of the visit read $U_v$
and put
\begin{equation}\label{eq:mark}
 X_v=1_{\{\text{good visit}\}}1_{\{\pi_v U_v<1-\rho\}} .
\end{equation}
Accept the visit if $X_v=1$ and reject it otherwise. In either case
remove the active group from the list, record $G(v)=G$ and add $G$
to $\mathcal K$.

On acceptance, consider each of the two forward indices in turn.
If it is unretired and has no waiting group, give it the first $M$
sites of $O$ in its box, in a fixed order. On rejection, permanently
retire the indices in $\mathcal N(v)\cap\mathcal L$ and remove
any groups waiting there. Each index is visited at most once.
Every retained discovery has an open path from $A_0$ by construction.

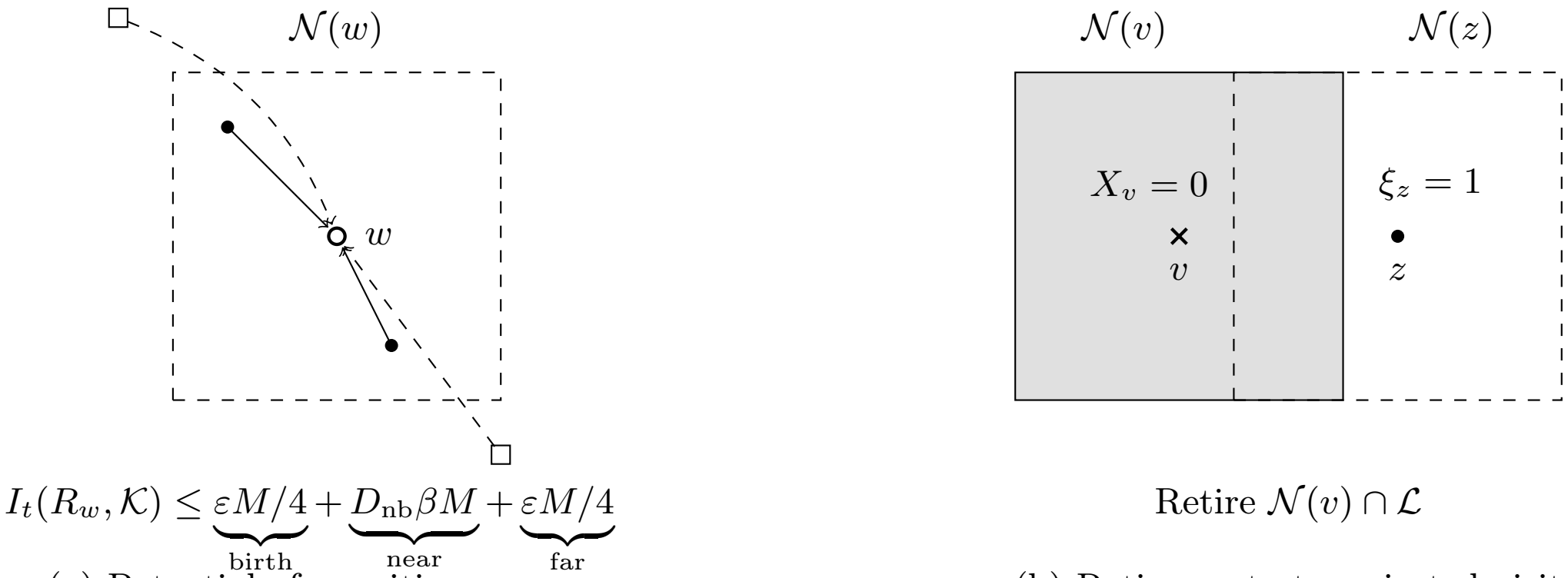
\begin{figure}[!htbp]
\centering
\begin{minipage}[t]{.49\linewidth}
\centering
\begin{tikzpicture}[x=.47cm,y=.47cm,font=\footnotesize]
 \path (0,-4.25) (0,4.25);
 \draw[dashed] (-3,-3) rectangle (3,3);
 \node[above=2pt] at (0,3) {$\mathcal N(w)$};
 \foreach \x/\y in {-2/2,1/-2}{
   \draw[->,shorten >=3pt] (\x,\y) -- (0,0);
   \fill (\x,\y) circle (1.6pt);
 }
 \foreach \x/\y in {-4/4,3/-4}{
   \draw[fill=white] (\x,\y) +(-.17,-.17) rectangle +(.17,.17);
 }
 \draw[dashed,->,shorten <=2.5pt,shorten >=3pt]
   (-4,4) to[bend left=23] (0,0);
 \draw[dashed,->,shorten <=2.5pt,shorten >=3pt] (3,-4) -- (0,0);
 \draw[fill=white,thick] (0,0) circle (2pt);
 \node[right=3pt] at (0,0) {$w$};
\end{tikzpicture}

{\footnotesize\raisebox{0pt}[2.2ex][2.8ex]{$\displaystyle I_t(R_w,\mathcal K)\le \underbrace{\varepsilon M/4}_{\text{birth}}+\underbrace{D_{\mathrm{nb}}\beta M}_{\text{near}}+\underbrace{\varepsilon M/4}_{\text{far}}$}\par}\smallskip{\footnotesize (a) Potential of a waiting group\par}
\end{minipage}\hfill
\begin{minipage}[t]{.49\linewidth}
\centering
\begin{tikzpicture}[x=.47cm,y=.47cm,font=\footnotesize]
 \path (0,-4.25) (0,4.25);
 \fill[black!12] (-3,-3) rectangle (3,3);
 \draw (-3,-3) rectangle (3,3);
 \draw[dashed] (1,-3) rectangle (7,3);
 \node[above=2pt] at (-1,3) {$\mathcal N(v)$};
 \node[above=2pt] at (5,3) {$\mathcal N(z)$};
 \draw[thick] (-.14,-.14) -- (.14,.14) (-.14,.14) -- (.14,-.14);
 \node[below=3pt] at (0,0) {$v$};
 \node[above=5pt] at (-.55,0) {$X_v=0$};
 \fill (4,0) circle (1.6pt);
 \node[below=3pt] at (4,0) {$z$};
 \node[above=5pt] at (4.6,0) {$\xi_z=1$};
\end{tikzpicture}

{\footnotesize\raisebox{0pt}[2.2ex][2.8ex]{$\displaystyle \text{Retire }\mathcal N(v)\cap\mathcal L$}\par}\smallskip{\footnotesize (b) Retirement at a rejected visit\par}
\end{minipage}
\caption{A waiting group at $w$ receives a bounded contribution from
each nearby visit (dots) and a single bound for all distant visits
(squares). Rejection at $v$ retires the indices in the shaded square.
When $\xi_z=1$, all marks in the dashed square are one, so $z$ lies
outside every such retirement square.}
\label{fig:reservoir-retirement}
\end{figure}

The boxes $\mathcal B_w$ are disjoint, so at a visit to $v$ every
other waiting group lies in $H$. The exploration avoids $H$, and
$t\ge1$ gives $\eta_t\cap A=\varnothing$. Hence $O\subseteq\eta_t$
is disjoint from the entire set $\mathcal K=H\cup A$ present at
the start of the visit.

Each edge tested during the visit has a parent in $G\setminus O$,
even in a discarded batch. When $G$ is added to $\mathcal K$, this
parent lies outside all waiting groups, since new groups are chosen
from $O$. It stays outside them because $\mathcal K$ increases and
each later terminal layer is disjoint from the preceding $\mathcal K$.

Consequently every previously tested edge has an endpoint in $H$
at the start of the visit. By Section~\ref{sec:sir}, given
$\mathscr H_{n-1}$ the bonds with both endpoints outside $H$ have
their original product law. Averaging over the bonds in
$\Lambda_v\setminus H$ gives $\pi_v$ as
a function of $\mathcal K$ and the waiting groups. These sets take
only finitely many values since all earlier discoveries lie in
$A_0\cup\bigcup_{j<n}\Lambda_{v(j)}$.

Suppose we visit $w\ne o$. Write $\mathcal K_w$ for the set of
sites retained by the time $R_w$ was formed and $J_w$ for the
indices visited while it waited. By \eqref{eq:birth},
$I_t(R_w,\mathcal K_w)\le\varepsilon M/4$. Every visit to
$J_w\cap\mathcal N(w)$ was accepted, since rejection at
$v\in\mathcal N(w)$ retires $w$. At most $D_{\mathrm{nb}}$ such visits occurred
(see Figure~\ref{fig:reservoir-retirement}).
At the start of the visit to $w$,
\[
 H\subseteq\mathcal K\subseteq
 \mathcal K_w\cup\bigcup_{v\in J_w\cap\mathcal N(w)}G(v)
 \cup H_{\mathrm{far}}(w).
\]
By subadditivity, \eqref{eq:near} and \eqref{eq:far},
\begin{align*}
 I_t(R_w,H)\le I_t(R_w,\mathcal K)
 &\le I_t(R_w,\mathcal K_w)
   +\sum_{v\in J_w\cap\mathcal N(w)} I_t(R_w,G(v))
   +I_t(R_w,H_{\mathrm{far}}(w))\\
 &\le\varepsilon M/4+D_{\mathrm{nb}}\beta M+\varepsilon M/4
 =3\varepsilon M/4 .
\end{align*}
At $o$ the immune set is empty, and thereafter the records cover
$\mathcal K$ since $A_0\subseteq G(o)$. Proposition~\ref{prop:visit}
therefore gives $\pi_v\ge1-\rho$ at every visit.

\subsection{Independent marks}
For $v=v(n)$, the presence of a waiting group is $\mathscr H_{n-1}$-measurable.
If one is present, $U_v$ is independent of both the past and the
bond tests of this visit. By \eqref{eq:mark},
\[
 \PP(X_v=1\mid\mathscr H_{n-1})
 =\pi_v\,\frac{1-\rho}{\pi_v}=1-\rho .
\]
The same conditional probability holds at a site with no waiting
group, even after the list has emptied. Iterated conditioning gives,
for $b_1,\ldots,b_n\in\{0,1\}$,
\[
 \PP(X_{v(1)}=b_1,\ldots,X_{v(n)}=b_n)
 =\prod_{j=1}^n(1-\rho)^{b_j}\rho^{1-b_j}.
\]
Putting $X_v=1_{\{U_v<1-\rho\}}$ outside $\mathcal L$ gives an iid
field on $\Z^2$.

\subsection{An infinite path}
Define
\[
 \xi_w=\prod_{v\in\mathcal N(w)} X_v,\qquad w\in\Z^2 .
\]
Sets of indices at maximum-norm distance greater than $2r$ use
disjoint sets of marks. Thus the field is $2r$-dependent in the maximum norm
(and $4r$-dependent in the nearest-neighbor graph distance). In particular
\[
 \PP(\xi_w=1\mid\sigma(\xi_z:|w-z|_\infty>2r))
 =(1-\rho)^{D_{\mathrm{nb}}}\ge 1-D_{\mathrm{nb}}\rho .
\]
Since $r$ is fixed, the domination theorem of Liggett, Schonmann
and Stacey~\cite[Theorem 0.0(i),(ii)]{liggett1997} gives domination
of an iid site field of density arbitrarily close to one for small
enough $\rho$. Independent east--north site percolation has critical
probability strictly less than one by Durrett's contour estimate
\cite[Section 10, (1), p.~1026]{Durrett1984}, with time $v_1+v_2$
and space $v_1-v_2$. Fix $\rho$ so that the probability of an
infinite oriented path from $o$ on which $\xi=1$ is at least
$c_*>0$, uniformly in $R$.

Each index of such a path is protected from retirement, since all
marks in its neighborhood equal one. The initial group is visited
and accepted. When a path vertex is accepted, its successor lies
on the next level and either has a waiting group or receives one.
This group remains until its turn, when its mark guarantees
acceptance. By induction the exploration reaches infinitely many
disjoint boxes.

\begin{proof}[Proof of Theorem~\ref{thm:main}]
With the preceding choice of $\rho$, take $\theta_d=\theta_0$
from Proposition~\ref{prop:visit}. Fix $\theta\ge\theta_d$ and take
$R$ large enough for that proposition and for $B_R\ge\theta$,
$t\ge1$ and $|\mathcal B_o|\ge M$. Then infinitely many vertices are connected
to $A_0$ with probability at least $c_*$. Since $A_0$ is finite, at least one of its sites then lies in
an infinite cluster. By translation invariance,
\[
 c_*\le\PP_p\Big(\bigcup_{a\in A_0}\{|\mathcal C(a)|=\infty\}\Big)
 \le\sum_{a\in A_0}\PP_p(|\mathcal C(a)|=\infty)
 =M\PP_p(|\mathcal C(0)|=\infty).
\]
Thus the survival probability is at least $c_*/M\ge
c_*\theta/[(K+1)B_R]$.

For the upper bound in \eqref{eq:survival} let $u$ be the survival probability of a single
free family. For $Y$ binomial with parameters $V,p$ the branching
property gives $1-u=\E(1-u)^Y$. Since
$g_{k+1}(u)-g_k(u)=u[1-(1-u)^k]\ge0$ and $g_2(u)=u^2$,
\[
 (m-1)u=\E[Yu-1+(1-u)^Y]=\E g_Y(u)\ge u^2\PP(Y\ge2).
\]
Now $\PP(Y\ge2)\to1-2/e>0$ by Poisson convergence. The branching
comparison therefore gives
\[
 \PP_p(|\mathcal C(0)|=\infty)\le u
 \le\frac{m-1}{\PP(Y\ge2)}\le C\theta/B_R .
\]
Taking $\theta=\theta_d$ gives the critical probability bound.
\end{proof}

\section*{Acknowledgments}
The author is grateful to his advisor, Jieliang Hong, for suggesting
the problem that motivated this work.

\bibliographystyle{amsplain}
\bibliography{references}
\end{document}